\documentclass[11pt,a4paper]{article}
\usepackage[T1]{fontenc}
\usepackage[utf8]{inputenc}
\usepackage[english]{babel}
\usepackage{lmodern,microtype,amsmath,amssymb,amsthm,mathtools,booktabs}
\usepackage[margin=26mm]{geometry}
\usepackage{graphicx,xcolor}
\usepackage{tikz}
\usepackage{pgfplots}
\pgfplotsset{compat=1.18}
\usepgfplotslibrary{groupplots}
\usetikzlibrary{arrows.meta,positioning}
\usepackage{cite}
\usepackage[hidelinks]{hyperref}
\hypersetup{pdftitle={Monotonicity of entropy in a quintic Newton family},
  pdfauthor={Francisco Balibrea and Henrique M. Oliveira}}
\newtheorem{theorem}{Theorem}[section]
\newtheorem{proposition}[theorem]{Proposition}
\newtheorem{lemma}[theorem]{Lemma}
\newtheoremstyle{articledefinition}
  {\topsep}{\topsep}{\normalfont}{}{\bfseries}{.}{.5em}{}
\theoremstyle{articledefinition}
\newtheorem{definition}{Definition}
\theoremstyle{plain}
\newcommand{\R}{\mathbb R}
\newcommand{\C}{\mathbb C}
\newcommand{\Z}{\mathbb Z}
\newcommand{\Id}{\mathrm{Id}}
\DeclareMathOperator{\im}{im}
\DeclareMathOperator{\sgn}{sgn}
\newcommand{\eps}{\varepsilon}
\title{Monotonicity of entropy in a quintic Newton family}
\author{Francisco Balibrea\textsuperscript{1}\qquad Henrique M. Oliveira\textsuperscript{2}\\[6pt]
\small \textsuperscript{1}Departamento de Matem\'aticas, Universidad de Murcia, Murcia, Spain\\
\small \texttt{balibrea@um.es}\\[5pt]
\small \textsuperscript{2}Centro de An\'alise Matem\'atica, Geometria e Sistemas Din\^amicos (CAMGSD),\\
\small Departamento de Matem\'atica, Instituto Superior T\'ecnico, Universidade de Lisboa,\\
\small Av. Rovisco Pais 1, 1049--001 Lisbon, Portugal\\[3pt]
\small \texttt{henrique.m.oliveira@tecnico.ulisboa.pt}\\}
\date{}
\begin{document}
\maketitle
\begin{center}
\textit{In memory of our friends
Orlando Freitas (1966--2005)
and José Sousa Ramos (1948--2007).}
\end{center}
\begin{abstract}
We prove that the topological entropy of the real Newton maps associated with $x^5-cx+1$ is nondecreasing throughout the interval of positive real parameters for which the quintic polynomial has a unique real root. We provide a complete parameter argument for this previously announced result by orienting critical encounters and proving that the number of turning points of every iterate is nondecreasing. A reduced kneading determinant also yields two exact entropy values. We determine the logarithmic decay of entropy near zero and show that its continuous extension is not Hölder continuous.
\end{abstract}



\section{Introduction}\label{sec:intro}
For a polynomial, Newton's method converges at least quadratically near a simple root, but this local property does not determine the behaviour of the iteration away from the solution. The family $p_c(x)=x^5-cx+1$, with $0<c<5\,2^{-8/5}$, illustrates the difficulty: the real root is unique and simple, but the dynamics away from it changes with $c$.

Hurley and Martin \cite{HurleyMartin1984} showed that Newton iteration can have positive entropy and infinitely many periodic points.

At $c=4^{1/5}$ the Newton map $F_c$ has the orbit
\[
 0\longmapsto 1/c\longmapsto0.
\]
The cycle has period two and multiplier $(F_c^2)'(0)=0$ because $F_c'(0)=0$. Therefore,  it is superattracting, and an open set of real initial conditions converges to this two-cycle.

In this article we prove that the topological entropy of $F_c$ is nondecreasing with $c$. In this family, entropy is the logarithmic growth rate of the number of admissible itineraries, specified by the monotone branches visited by successive iterates. This produces an ordering of the complexity of Newton iteration when the real root remains unique and its local convergence properties do not change.

\paragraph{Earlier work.}
Balibrea, Freitas, and Sousa Ramos \cite[Theorem~4 and Corollary~2]{Balibrea2005} and Balibrea \cite[Theorem~3.1]{Balibrea2010} stated this monotonicity result. Such papers proposed extending Tsujii's argument for the quadratic family \cite{Tsujii2000}. We supply the full parameter argument, proving the orientation of critical relations on which that extension depends.

The proof counts the turning points of each iterate. All critical points except $0$ are fixed roots; we call $0$ the free critical point. On the real projective line, the count can change only when its orbit returns to $0$ or reaches the real root. We show that at each first encounter the new preimages occur for larger parameter values. Thus, the number of turning points of every iterate is nondecreasing, and the entropy formula in terms of monotonicity intervals gives the result \cite{MisiurewiczSzlenk1980,MilnorThurston1988}.

We use the transversality results of Levin, Shen, and van Strien \cite{LSS2019,LSS2020}. In critical-value coordinates, the five relations requiring the roots to be fixed points define the Newton curve. All five roots enter the calculation, including the two nonreal conjugate pairs. Conjugation makes the transversality determinant real. Bounded lifts of holomorphic motions establish its sign, and a direct calculation at the period-two parameter fixes the orientation along the curve. 

The homological reduction of \cite{OliveiraHomologia2026} for the entropy calculation, following the work on discontinuous bimodal maps \cite{Oliveira2015}, is also used in this article.

The reduced determinant is obtained using two scalar series. Its first positive zero is $e^{-h(c)}$ \cite{RughTan2015}. We compute $h(c)$ exactly at the period-two parameter and when the critical value reaches a pole.

As $c\downarrow0$, the entropy satisfies $h(c)\sim\log(5/4)\log\log(1/c)/\log(1/c)$. The coefficient is the logarithm of the multiplier at infinity, and the continuous extension at zero is not H\"older with any positive exponent (Proposition~\ref{prop:entropy-zero}).

\paragraph{Organisation of the paper.}
The real family and main theorem appear in Section~\ref{sec:real}, and the determinant in Section~\ref{sec:homology}. The monotonicity proof follows in Sections~\ref{sec:coordinates}--\ref{sec:orientation} (orientation) and~\ref{sec:branches} (turning-point count).

\section{Real dynamics and entropy}\label{sec:real}
We work on the Riemann sphere $\widehat\C=\C\cup\{\infty\}$ and its real circle $\widehat\R=\R\cup\{\infty\}$. For a nonconstant rational map $F$, the local degree at $z_0$ is the order of the first nonzero term of $F$ in local coordinates centred at $z_0$ and $F(z_0)$. At $\infty$ we use the reciprocal coordinate. A point of local degree $e>1$ is critical, with multiplicity $e-1$, and a point of local degree one is regular. For a real rational map, a turning point is a point of $\widehat\R$ where the direction of monotonicity reverses. This occurs precisely when the local degree is even.

\subsection{The quintic family and its branches}
\begin{definition}[Newton map]\label{def:newton-map}
{For any $f:\R\to\R$ that is differentiable on $\R$, its Newton map $N(f):D_f\to\R$ is
\[
 D_f=\{x\in\R:f'(x)\ne0\},\qquad N(f)(x)=x-\frac{f(x)}{f'(x)}\quad(x\in D_f).
\]
For a nonconstant polynomial $P\in\C[z]$, let $N_P$ be the rational map on $\widehat\C$ given by $z-P(z)/P'(z)$ after cancellation. For real $P$, this map extends $N(P)$.}
\end{definition}
For a self-map $f:X\to X$, $f^{\circ n}$ denotes the composition of $n$ copies of $f$ for $n\geq1$, and $f^{\circ0}=\Id_X$. We abbreviate $f^{\circ n}$ to $f^n$ throughout. We take $F_c=N_{p_c}$, where
\begin{equation}\label{eq:family}
 p_c(x)=x^5-cx+1,\qquad
 F_c(x)=\frac{4x^5-1}{5x^4-c},\qquad
 0<c<c_*:=5\,2^{-8/5}.
\end{equation}
Let $a=(c/5)^{1/4}$ and $v=1/c$. Since
\[
 p_c'(x)=5(x^4-a^4),\qquad p_c(-a)=1+4a^5>0,\qquad p_c(a)=1-4a^5>0,
\]
the polynomial has exactly one real root, denoted by $r=r(c)$, and $r<-a$. A multiple complex root would satisfy $p_c=p_c'=0$, hence $4z^5=1$ and $c=5z^4$; for positive real $c$ this gives $c=c_*$. Naturally, all the five roots are simple on the open parameter interval. At $c=c_*$, the positive critical point $a=2^{-2/5}$ is a double root; for $c>c_*$, the polynomial has three real roots. Thus $(0,c_*)$ is the maximal interval of positive parameters with a unique real root. We exclude $c=0$, where the two real poles merge at $0$ and the free critical value is $\infty$. Put
\[
 (c_0,c_1,c_2,c_3,c_4,c_5)=(-\infty,r,-a,0,a,+\infty),
 \qquad J_j=(c_j,c_{j+1})\quad(0\leq j\leq4).
\]
Write $\eps_j=+1$ if $F_c$ is increasing on $J_j$ and $\eps_j=-1$ if it is decreasing. The branch orientations form the word $\eps=(+,-,-,+,+)$, since
\begin{equation}\label{eq:derivative}
 F_c'(x)=\frac{20x^3p_c(x)}{(5x^4-c)^2}.
\end{equation}
The real critical points are $r$, a quadratic maximum, and the free critical point $0$, a minimum of local degree four. The root $r$ is fixed, and the free critical value is $F_c(0)=v$. The branch images are
\[
 F_c(J_0)=F_c(J_1)=(-\infty,r),\qquad
 F_c(J_2)=F_c(J_3)=(v,\infty),\qquad F_c(J_4)=\R.
\]
The poles $\pm a$ are simple, and their numerators do not vanish, so they are regular points of the map on $\widehat\R$. In the coordinate $y=1/x$ at infinity,
\[
 \frac1{F_c(1/y)}=y\frac{5-cy^4}{4-y^5}.
\]
Thus infinity is a regular fixed point with multiplier $5/4$. 

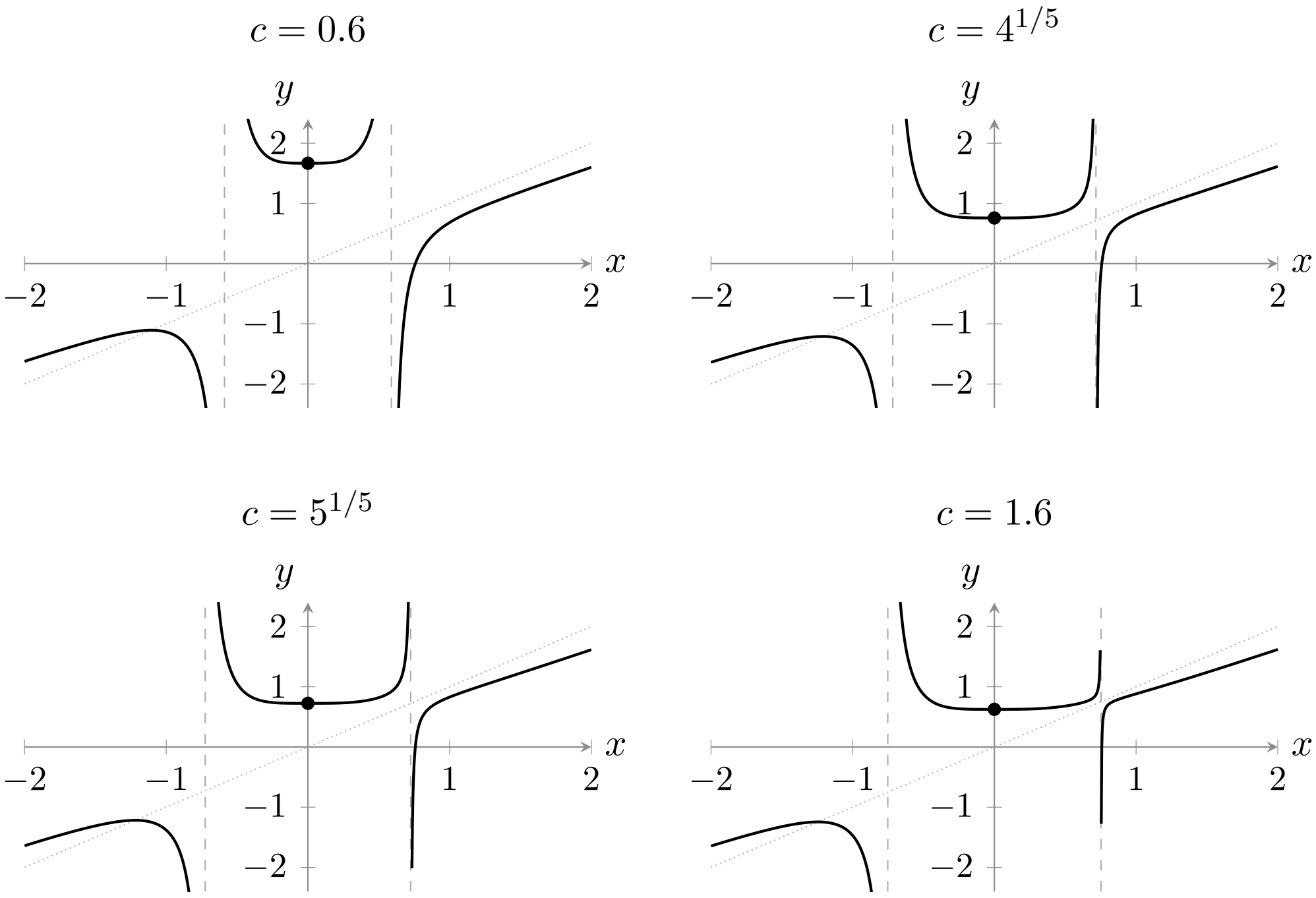
\begin{figure}[tbp]
\centering
\begingroup
\newcommand{\newtonpanel}[2]{%
  \nextgroupplot[title={#2}]
  \pgfmathsetmacro{\newtonparam}{#1}%
  \pgfmathsetmacro{\newtonpole}{(\newtonparam/5)^(.25)}%
  \pgfmathsetmacro{\newtonvalue}{1/\newtonparam}%
  \addplot[gray!60,densely dotted,domain=-2:2,samples=2] {x};
  \addplot[gray!65,dashed] coordinates {(-\newtonpole,-2.4) (-\newtonpole,2.4)};
  \addplot[gray!65,dashed] coordinates {(\newtonpole,-2.4) (\newtonpole,2.4)};
  \addplot[black,thick,domain=-2:-\newtonpole-.002,samples=350]
    {(4*(x)^5-1)/(5*(x)^4-\newtonparam)};
  \addplot[black,thick,domain=-\newtonpole+.002:\newtonpole-.002,samples=450]
    {(4*(x)^5-1)/(5*(x)^4-\newtonparam)};
  \addplot[black,thick,domain=\newtonpole+.002:2,samples=350]
    {(4*(x)^5-1)/(5*(x)^4-\newtonparam)};
  \addplot[only marks,mark=*,mark size=1.7pt,black]
    coordinates {(0,\newtonvalue)};
}
\begin{tikzpicture}
\begin{groupplot}[
  group style={group size=2 by 2,horizontal sep=1.2cm,vertical sep=1.95cm},
  width=.46\textwidth,height=4.48cm,
  xmin=-2,xmax=2,ymin=-2.4,ymax=2.4,
  axis lines=middle,axis line style={gray!90,thin},
  xtick={-2,-1,1,2},ytick={-2,-1,1,2},
  tick label style={font=\small},
  title style={font=\normalsize,at={(.5,1.15)},anchor=south},
  xlabel={$x$},ylabel={$y$},
  xlabel style={at={(axis description cs:1,.5)},anchor=west},
  ylabel style={at={(axis description cs:.5,1)},anchor=south east},
  unbounded coords=jump,restrict y to domain=-3:3,
  clip=true,enlargelimits=false]
\newtonpanel{.6}{$c=0.6$}
\newtonpanel{4^(.2)}{$c=4^{1/5}$}
\newtonpanel{5^(.2)}{$c=5^{1/5}$}
\newtonpanel{1.6}{$c=1.6$}
\end{groupplot}
\end{tikzpicture}
\endgroup
\caption{The Newton maps on common axes. Solid curves show $F_c$; dashed vertical lines mark the poles $\pm a$; the dotted diagonal is $y=x$; the filled point is $(0,v)$. At $c=4^{1/5}$ the critical orbit has period two. At $c=5^{1/5}$ its first image is the positive pole. The graph retains five monotone branches throughout, while the itineraries of their images change.}
\label{fig:maps}
\end{figure}

Figure~\ref{fig:maps} shows four parameters on the same axes. We use the notation
\[
 c_{\mathrm{per}}=4^{1/5},\qquad c_{\mathrm{pole}}=5^{1/5}.
\]
At the first of these values, $0\mapsto v\mapsto0$; at the second, $v=a$. Both will produce exact entropy calculations in Section~\ref{sec:homology}.

% Native PGFPlots figures: the curves are evaluated directly from F_c.

\subsection{Cylinders and entropy}
We use the topological entropy of the continuous map $F_c:\widehat\R\to\widehat\R$. To specify the convention, fix a metric $\mathrm d$ inducing the circle topology and, for $n\geq1$, put
\[
 \mathrm d_{n,c}(x,y)=\max_{0\leq j<n}\mathrm d(F_c^j(x),F_c^j(y)).
\]
For $\delta>0$, a subset of $\widehat\R$ is $(n,\delta)$-separated if distinct points have $\mathrm d_{n,c}$-distance greater than $\delta$. If $s_n(c,\delta)$ is the largest cardinality of such a set, the Bowen definition \cite{Bowen1971} is
\[
 h(c):=h_{\mathrm{top}}(F_c|_{\widehat\R})
 =\lim_{\delta\downarrow0}\limsup_{n\to\infty}\frac1n\log s_n(c,\delta).
\]
It agrees with the Adler--Konheim--McAndrew open-cover definition \cite{Adler1965} on the compact circle and is independent of the chosen compatible metric.

\begin{definition}[Cylinders and admissible words]\label{def:cylinders}
For $w=(i_0,\ldots,i_{n-1})\in\{0,\ldots,4\}^n$, define the cylinder
\[
 C_c(w)=\{x\in\R:F_c^j(x)\in J_{i_j}\text{ for }0\leq j<n\}.
\]
A word is admissible when its cylinder is nonempty. Denote the number of admissible words of length $n$ by $\ell_n(F_c)$.
\end{definition}
Each nonempty cylinder is an open interval, since it is obtained by successive pullbacks along continuous, strictly monotone branches. For this partition the entropy formula is
\begin{equation}\label{eq:entropy}
 h(c)=\lim_{n\to\infty}\frac1n\log\ell_n(F_c).
\end{equation}
The limit exists by submultiplicativity. Lemma~\ref{lem:entropy-count} derives \eqref{eq:entropy} from the monotonicity-interval formula of \cite{MisiurewiczSzlenk1980}, accounting for the extra cuts at the poles and at $\infty$. Cutting the circle at $\infty$ and using $x\mapsto(2/\pi)\arctan x$ on $\R$ gives the interval model of \cite{OliveiraHomologia2026,RughTan2015}. Its two ends represent the two approaches to the same projective point. The cylinders use open branches, so an orbit that hits a cut before time $n$ contributes no word of length $n$. All logarithms are natural.

\begin{theorem}\label{thm:main}
The function $h$ is nondecreasing on $(0,c_*)$.
\end{theorem}

The family $c\mapsto F_c|_{\widehat{\mathbb R}}$ depends
smoothly on $c$ in the $C^1$ topology and has two turning
points throughout $(0,c_*)$. By the continuity theorem
of Misiurewicz~\cite{Mis95}, the entropy function $h$
is continuous on this interval.

\section{Homological reduction and the scalar determinant}\label{sec:homology}
Freitas and Sousa Ramos \cite{FreitasSousaRamos2005} used kneading determinants to study the entropy of $\star$-products in this quintic family.
\subsection{Germs and the signed boundary}
\begin{definition}[One-sided germs]\label{def:germs}
{Let $I=[-\infty,+\infty]$ be the ordered interval obtained by cutting $\widehat\R$ at $\infty$. For $x\in\R$, the left germ $x^-=(x,-1)$ and the right germ $x^+=(x,+1)$ specify the side from which $x$ is approached. We order them by $x^-<x<x^+$. At the endpoints of $I$ only the inward germs $(-\infty)^+$ and $(+\infty)^-$ occur \cite[Section~2.2]{OliveiraHomologia2026}.

For a germ $x^\sigma$ on the side belonging to $J_j$, let $y=\lim_{u\to x^\sigma}F_c(u)$ in $I$. Its image germ is
\[
 \widehat F_c(x^\sigma)=y^{\eps_j\sigma},\qquad \sigma\in\{-1,1\}.
\]}
\end{definition}
The basis vectors $e_i$ of $E=\R^4$ correspond to the four interior cuts $c_i$. The space $V=\R^{\mathcal G}$ has one basis vector $[g]$ for each distinct image germ $g$ of an interior cut, with
\[
 \mathcal G=\{g_r,g_-,g_+,g_v\},\qquad
 g_r=r^-,\quad g_-=(-\infty)^+,\quad g_+=(+\infty)^-,\quad g_v=v^+.
\]
\begin{definition}[Signed boundary]\label{def:signed-boundary}
The signed boundary $\partial_\eps:E\to V$ is the linear map determined by
\[
 \partial_\eps e_i=\eps_i[\widehat F_c(c_i^+)]-\eps_{i-1}[\widehat F_c(c_i^-)]\qquad(1\leq i\leq4).
\]
\end{definition}
For the four interior cuts,
\begin{equation}\label{eq:boundary}
 \partial_\eps e_1=-2[g_r],\quad
 \partial_\eps e_2=[g_-]-[g_+],\quad
 \partial_\eps e_3=2[g_v],\quad
 \partial_\eps e_4=[g_-]-[g_+].
\end{equation}
The third column uses $\widehat F_c(0^-)=\widehat F_c(0^+)=v^+$, since $0$ is a local minimum. Following \cite[Section~3.1]{OliveiraHomologia2026}, take $E$ in degree one and $V$ in degree zero. The boundary space, its rank and the homology of this two-term complex are
\[
 \mathcal B_\eps=\im\partial_\eps,\qquad r_\eps=\dim\mathcal B_\eps,
 \qquad H_1^\eps=\ker\partial_\eps,\qquad H_0^\eps=V/\mathcal B_\eps.
\]
The two pole columns coincide. Since the three distinct columns are linearly independent,
\[
 r_\eps=3,\qquad H_1^\eps=\R(e_2-e_4),\qquad\dim H_0^\eps=1.
\]

\subsection{Signed itineraries and determinant reduction}
\begin{definition}[Signed itinerary and kneading matrix]\label{def:kneading}
For a germ $g$, let $\varphi_i(g)=-1/2$ to the left of $c_i$ and $+1/2$ to its right, and put $\varphi=(\varphi_1,\ldots,\varphi_4)^{\mathsf T}$. Let $\eps(g)$ denote the orientation of the branch from which $g$ approaches its base point. Put $\eps^{(0)}(g)=1$ and $\eps^{(j)}(g)=\prod_{k=0}^{j-1}\eps(\widehat F_c^{\,k}g)$ for $j\geq1$. The signed itinerary of $g$ is the vector series
\[
 \theta(g,t)=\sum_{j\geq0}t^j\eps^{(j)}(g)\varphi(\widehat F_c^{\,j}g).
\]
The rule $K_t[g]=\theta(g,t)$ for $g\in\mathcal G$ defines a linear map from $V$ into $E[[t]]$, the space of formal series with coefficients in $E$. Extending the operators over $\R[[t]]$, define the kneading matrix $N(t)$, its reduction $R_\eps(t)$ and its determinant $D_{F_c}(t)$ by
\[
 N(t)=\Id_E+tK_t\partial_\eps,\qquad
 R_\eps(t)=(\Id_V+t\partial_\eps K_t)|_{\mathcal B_\eps},\qquad
 D_{F_c}(t)=\det N(t).
\]
\end{definition}

Let $\pi$ denote the quotient map and let
$\overline N(t)([x])=[N(t)x]$. The boundary induces the
isomorphism $\overline{\partial}_\eps([x])=\partial_\eps x$,
and the following diagram commutes:
\[
\begin{tikzpicture}[>=Stealth,baseline=(current bounding box.center)]
\node (e1) at (0,0) {$E[[t]]$};
\node (q1) at (4.5,0) {$(E/H_1^\eps)[[t]]$};
\node (b1) at (9,0) {$\mathcal B_\eps[[t]]$};

\node (e2) at (0,-1.3) {$E[[t]]$};
\node (q2) at (4.5,-1.3) {$(E/H_1^\eps)[[t]]$};
\node (b2) at (9,-1.3) {$\mathcal B_\eps[[t]]$};

\draw[->] (e1)--node[above] {$\pi$} (q1);
\draw[->] (q1)--node[above] {$\overline{\partial}_\eps$}
                    node[below] {$\sim$} (b1);

\draw[->] (e2)--node[above] {$\pi$} (q2);
\draw[->] (q2)--node[above] {$\overline{\partial}_\eps$}
                    node[below] {$\sim$} (b2);

\draw[->] (e1)--node[left] {$N(t)$} (e2);
\draw[->] (q1)--node[left] {$\overline N(t)$} (q2);
\draw[->] (b1)--node[right] {$R_\eps(t)$} (b2);
\end{tikzpicture}
\]

The general homological reduction \cite[Theorem~3.2]{OliveiraHomologia2026} gives
\[
 D_{F_c}(t)=\det R_\eps(t).
\]
Here $N(t)$ is the identity on $H_1^\eps$, and $R_\eps(t)$ is its induced operator on $E/H_1^\eps\simeq\mathcal B_\eps$. All series converge for $|t|<1$.

Put $S(t)=(S_1(t),\ldots,S_4(t))^{\mathsf T}=\theta(g_v,t)$ and $\mathbf1=(1,1,1,1)^{\mathsf T}$. The germs $g_r,g_-,g_+$ are fixed with positive orientation, and
\[
 K_t[g_r]=K_t[g_-]=-\frac{\mathbf1}{2(1-t)},\qquad
 K_t[g_+]=\frac{\mathbf1}{2(1-t)}.
\]
Thus $K_t([g_r]-[g_-])=0$: the root germ and the negative endpoint germ have the same signed itinerary producing a further reduction, beyond the relation between the poles.
Define the scalar series
\[
 U_c(t)=2S_3(t),\qquad
 V_c(t)=2\bigl(S_1(t)-S_2(t)-S_4(t)\bigr).
\]

\begin{proposition}\label{prop:det}
For $|t|<1$,
\begin{equation}\label{eq:scalar}
(1-t)D_{F_c}(t)=1-2t+t(1-2t)U_c(t)-t^2V_c(t).
\end{equation}
The entropy is positive, and $e^{-h(c)}$ is the smallest positive zero of $D_{F_c}$.
\end{proposition}
\begin{proof}
With $b=(1,-1,0,-1)$ and $e_3^{\mathsf T}=(0,0,1,0)$,
\[
 \Id_E+tK_t\partial_\eps
 =\Id_E+\frac{t}{1-t}\mathbf1 b+2tS e_3^{\mathsf T}.
\]
Sylvester's determinant identity reduces this to the determinant of
\[
 \begin{pmatrix}
 1-t/(1-t)&2t(S_1-S_2-S_4)\\
 t/(1-t)&1+2tS_3
 \end{pmatrix}.
\]
Multiplying this determinant by $1-t$ yields \eqref{eq:scalar}. The series converge in the unit disc because the coefficients of $S_i$ have absolute value $1/2$.

To prove positivity, let $T_c:\R\to(a,\infty)$ be the increasing inverse of $F_c|_{J_4}$. Since $F_c(x)<x$ on $J_4$ and there are no positive fixed points, $T_c^k(y)\to+\infty$. Choose $k$ such that $T_c^k(-a)>v$. Both central branches cover $(v,\infty)$. Their inverse images of $T_c^k([-a,a])$ are disjoint compact intervals in $(-a,a)$, and $F_c^{k+1}$ maps each of them monotonically onto $[-a,a]$. This is a two-branch horseshoe, giving $h(c)\geq\log2/(k+1)>0$.

For the first-zero assertion, our matrix $N(t)$ is the transpose of the unweighted interior kneading matrix in \cite[Appendix~B]{RughTan2015}. Since both outer branches have positive orientation, Proposition~B.2 there assures that $D_{F_c}(t)=(1-t)D_{\mathrm{RT}}(t)$, where $D_{\mathrm{RT}}$ is their full kneading determinant. The factor $1-t$ has no zero in the open unit disc, so their Theorem~2.3 identifies the first positive zero as $e^{-h(c)}$. This is also the reduction stated in \cite[Theorem~4.2]{OliveiraHomologia2026}.
\end{proof}

\subsection{Two exact entropy values}
\begin{figure}[htbp]
\centering
\includegraphics[width=\textwidth]{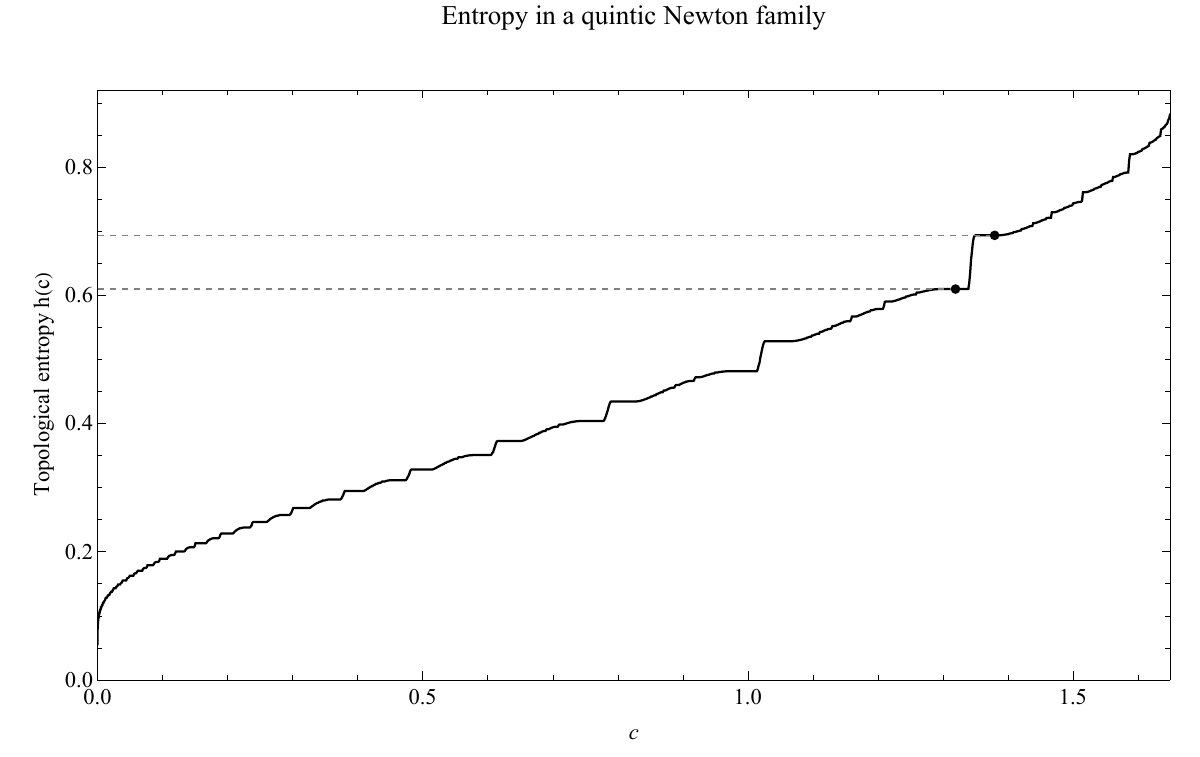}
\caption{Numerical approximation of topological entropy in the quintic Newton family for $0<c<c_*=5\,2^{-8/5}$. The marked points and dashed lines indicate the exact values $h(c_{\mathrm{per}})=\log\tau$ and $h(c_{\mathrm{pole}})=\log2$, where $\tau>1$ satisfies $\tau^3-\tau^2-\tau-1=0$; the entropy function is continuous.}
\label{fig:entropy}
\end{figure}

The formula includes parameters at which the critical orbit reaches a cut, since it uses germs. At $c=c_{\mathrm{per}}$, the orbit of $g_v$ alternates between $v^+$ and $0^+$, and
\[
 U_c(t)=\frac1{1-t},\quad V_c(t)=-\frac1{1+t},\quad
 D_{F_c}(t)=\frac{1-t-t^2-t^3}{(1-t)^2(1+t)}.
\]
At $c=c_{\mathrm{pole}}$, we have $v=a$ and $g_v\mapsto(-\infty)^+$, so
\[
 D_{F_c}(t)=\frac{(1+t)(1-2t)}{1-t}.
\]
At these two parameters, $h=\log\tau$ and $h=\log2$, respectively, where $\tau>1$ satisfies $\tau^3-\tau^2-\tau-1=0$. Figure~\ref{fig:entropy} marks both points on the numerical entropy curve.

Figure~\ref{fig:entropy} was computed with \texttt{Newton\_Entropy\_corrigido.nb}, using $600$ terms of each of $U_c$ and $V_c$. The orbit is evaluated with $400$ digits of working precision. The resulting polynomial is evaluated at machine precision: $4096$ sample points locate its first sampled sign change, which is refined by $48$ bisection steps. We use $101$ logarithmically spaced parameter values from $10^{-6}$ to $10^{-2}$ and $1201$ uniformly spaced values from $10^{-2}$ to $c_*(1-10^{-6})$, counting the common endpoint once.

\subsection{Entropy near zero}\label{subsec:entropy-zero}
Campos et al.\ \cite{CamposGarijoJarqueVindel2014} proved that periodic and capture parameters accumulate at zero. We determine the rate at which the entropy vanishes. The same logarithmic law occurs for survival sets of expanding circle maps \cite{CarminatiTiozzo2017}.

\begin{proposition}\label{prop:entropy-zero}
As $c\downarrow0$,
\begin{equation}\label{eq:entropy-zero}
 h(c)\sim\log(5/4)\frac{\log\log(1/c)}{\log(1/c)}.
\end{equation}
The extension $h(0)=0$ is continuous at zero and is not H\"older there with any positive exponent.
\end{proposition}
\begin{proof}
Put $I=(-a,a)$, $L=\log(1/c)$ and $\kappa=\log(5/4)$. Recall the inverse $T_c:\R\to(a,\infty)$ of the right branch from the proof of Proposition~\ref{prop:det}. For $c$ small enough that $v>a$, define
\[
 A_k=T_c^k(-a),\quad B_k=T_c^k(a),\qquad
 N=\min\{k\geq0:B_k>v\},\quad K=\min\{k\geq0:A_k>v\}.
\]
The inverse iterates tend to infinity, and $T_c(-a)>a$ implies
\[
 A_k<B_k<A_{k+1},\qquad K\in\{N,N+1\}.
\]
A visit to either central branch has its next image above $v$. If the next central visit follows $k$ iterates in $J_4$, that image belongs to $(v,\infty)\cap T_c^k(I)$, so $k\geq N$. For each $k\geq K$, the interval $T_c^k(I)$ lies above $v$. Pulling it back along the two central branches produces two branches of first return to $I$, each mapping onto $I$ in $k+1$ iterates. All intermediate images lie in $J_4$.

Let $\eta_n>0$ solve
\begin{equation}\label{eq:renewal-zero}
 e^{\eta_n}-1=2e^{-n\eta_n}.
\end{equation}
Count words over $\{2,3,4\}$ in which any two consecutive central symbols are separated by at least $N$ symbols $4$, and denote their number at length $m$ by $u_m$. Splitting according to the last symbol gives
\[
 u_m=u_{m-1}+2u_{m-N-1}\quad(m>N).
\]
The recurrence implies $\lim_{m\to\infty}m^{-1}\log u_m=\eta_N$. Once an itinerary enters $J_0$ or $J_1$, its remaining symbols are forced, since both branches map into $J_0$. Hence
\[
 \ell_m(F_c)\leq u_m+2\sum_{j=0}^{m-1}u_j,
\]
and \eqref{eq:entropy} implies $h(c)\leq\eta_N$.

For the lower bound, fix $M\geq K$ and retain the two return branches for each $K\leq k\leq M$. Every finite concatenation has a nonempty cylinder, obtained by successive inverse branches from $I$. Its central symbols determine the decomposition into return words. The generating function counting these concatenations by total length is
\[
 \frac{1}{1-2\sum_{k=K}^M t^{k+1}}.
\]
Its radius of convergence is $e^{-s_M}$, where $s_M>0$ satisfies $2\sum_{k=K}^M e^{-(k+1)s_M}=1$. By \eqref{eq:entropy}, $h(c)\geq s_M$. Letting $M\to\infty$ yields
\begin{equation}\label{eq:entropy-zero-bounds}
 \eta_{N+1}\leq\eta_K\leq h(c)\leq\eta_N.
\end{equation}

We next estimate $N$. For $x=T_c(y)$ and $y\geq1$,
\[
 \frac{y}{x}=\frac{4-x^{-5}}{5-cx^{-4}},\qquad
 \frac{x}{(5/4)y}=\frac{1-(c/5)x^{-4}}{1-(1/4)x^{-5}}.
\]
For $0<c\leq\bar c<1$, the first ratio is at most $4/(5-\bar c)<1$. The second identity implies
\[
 \left|\log\frac{T_c(y)}{(5/4)y}\right|\leq C y^{-4}
\]
with $C$ independent of $c$ and $y$. These errors are summable along the geometrically increasing inverse iterates. Since $B_1\to4^{-1/5}$ and $B_2\to T_0(4^{-1/5})>1$, where $T_0$ is the inverse of $F_0$ on $(0,\infty)$, summation gives $\log B_k=k\kappa+O(1)$ uniformly for $k\geq2$ and $c$ small. The inequalities $B_{N-1}\leq v<B_N$ now imply
\[
 N=\frac{L}{\kappa}+O(1).
\]
Finally, \eqref{eq:renewal-zero} implies $\eta_n\to0$ and, on writing $y_n=n\eta_n$,
\[
 y_n+\log y_n=\log(2n)+o(1).
\]
It follows that $\eta_n\sim(\log n)/n$. Substitution in \eqref{eq:entropy-zero-bounds} proves \eqref{eq:entropy-zero}. For every $\beta>0$, this also implies $h(c)/c^\beta\to\infty$, which excludes a H\"older estimate at zero.
\end{proof}

\section{Normalisation and critical-value coordinates}\label{sec:coordinates}
\subsection{Fixing the real critical points}
Write $s=-r>0$ and $\alpha=c/s^4$. The root equation reads $s^5-cs=1$, hence $s^5(1-\alpha)=1$ and $0<\alpha<1$. The conjugacy $x=sz$ transforms $F_c$ into
\begin{equation}\label{eq:normal}
 G_\alpha(z)=\frac{4z^5-(1-\alpha)}{5z^4-\alpha},\qquad
 c=\frac{\alpha}{(1-\alpha)^{4/5}}.
\end{equation}
The function $c(\alpha)$ is strictly increasing, since $c'(\alpha)=(1-\alpha)^{-9/5}(1-\alpha/5)>0$. The real root is $-1$, the free critical point is $0$, and its critical value is
\begin{equation}\label{eq:vnormal}
 \upsilon(\alpha)=\frac{1-\alpha}{\alpha},\qquad
 \upsilon'(\alpha)=-\frac1{\alpha^2}<0.
\end{equation}
The parameter interval for $\alpha$ is the image of $(0,c_*)$ under this change of variable. The other four roots form two conjugate pairs.

\subsection{A local family with independently varying critical values}
Fix one map $G_\alpha$. Its local multiplicity stratum consists of the nearby degree-five rational maps $g$ with six distinct critical points, labelled by continuation from $G_\alpha$, of respective multiplicities $(1,1,1,1,1,3)$ \cite[Theorem~2.1]{LSS2019}. Impose the normalisations
\[
 p_1=-1,\qquad p_6=0,\qquad g(\infty)=\infty.
\]
At the base map, $p_2,\ldots,p_5$ are the four nonreal roots. We call this normalised local family the slice and write $w_i=g(p_i)$ for its critical values.

\begin{lemma}\label{lem:coordinates}
The six critical values are local holomorphic coordinates on this slice.
\end{lemma}
\begin{proof}
The multiplicity stratum has dimension $6+3=9$ \cite[Theorem~2.1]{LSS2019}. If a tangent variation $\dot g$ preserves the critical values, then $\dot g/g'$ is holomorphic at every critical point because the multiplicities are preserved. At a pole the same argument applies in reciprocal range coordinates. Hence $\dot g/g'$ is a holomorphic vector field on the sphere. Conversely, such vector fields generate M\"obius precompositions, which preserve critical values.

On the slice, the vector field must vanish at $-1$, $0$, and $\infty$; the condition at infinity uses its regularity. A holomorphic vector field on the sphere with three distinct zeros vanishes identically. The three normalisations therefore remove the kernel, leaving a six-dimensional slice on which the critical-value differential is invertible. The inverse function theorem gives the coordinates.
\end{proof}

Denote this deformation by $g_w$ and its critical points by $p_i(w)$. Define the five fixed-root relations
\[
 R_i(w)=w_i-p_i(w)\qquad(1\leq i\leq5)
\]
and the matrix
\begin{equation}\label{eq:B}
 B(\alpha)=\left(\frac{\partial R_i}{\partial w_j}\right)_{1\leq i,j\leq5}
\end{equation}
at $G_\alpha$, taking the derivatives with the sixth critical value held fixed.
Each equation $R_i=0$ says that the corresponding critical point is fixed by $g_w$, although its position may vary with $w$.

\begin{lemma}\label{lem:B}
The matrix $B(\alpha)$ is invertible throughout the parameter interval. Its determinant is real and has constant sign.
\end{lemma}
\begin{proof}
Consider a variation $g_\varepsilon$ in the slice satisfying $\dot R_i=0$ for $1\leq i\leq5$ and $\dot w_6=0$, where dots denote derivatives at $\varepsilon=0$. All five finite fixed points have multiplier zero at the base map, so they admit analytic continuations $q_i(\varepsilon)$. Differentiating their fixed-point equations gives $\dot q_i=\dot g(p_i)=\dot w_i$. Hence $\dot R_i=\dot w_i-\dot p_i=0$ implies
\[
 q_i(\varepsilon)-p_i(\varepsilon)=O(\varepsilon^2),\qquad
 g_\varepsilon'(q_i(\varepsilon))=O(\varepsilon^2).
\]
The five points $q_i(\varepsilon)$ are the simple poles of $1/(z-g_\varepsilon(z))$, which vanishes at infinity. The residue at $q_i$ is $1/(1-g_\varepsilon'(q_i))=1+O(\varepsilon^2)$. For
$P_\varepsilon(z)=\prod_{i=1}^5(z-q_i(\varepsilon))$, partial fractions give
\[
 \frac1{z-g_\varepsilon(z)}
 =\frac{P_\varepsilon'(z)}{P_\varepsilon(z)}+O(\varepsilon^2),
 \qquad g_\varepsilon=N_{P_\varepsilon}+O(\varepsilon^2).
\]
Both identities hold to first order as identities of rational functions.

Since $P_0(0)\ne0$ and $P_0'(0)\ne0$, the identity $N_P'=PP''/(P')^2$ makes the multiplicity-three condition at $0$ explicit: the constant, linear and quadratic coefficients of $P_\varepsilon''$ must all be $O(\varepsilon^2)$. Hence
\[
 P_\varepsilon(z)=z^5-\alpha(\varepsilon)z+\eta(\varepsilon)
                  +O(\varepsilon^2).
\]
Moreover, $q_1(\varepsilon)=-1+O(\varepsilon^2)$, so
$\eta(\varepsilon)=1-\alpha(\varepsilon)+O(\varepsilon^2)$.
By \eqref{eq:vnormal}, $\dot w_6=0$ implies $\dot\alpha=0$. Thus the variation is zero, and the kernel of $B$ is trivial.

Complex conjugation fixes indices $1,6$; let $\Pi$ be its permutation matrix on the five root indices. By uniqueness of the coordinates, $\overline B=\Pi B\Pi^{-1}$, so $\det B$ is real. Continuity and invertibility of $B$ then keep this sign constant on the interval.
\end{proof}

The implicit function theorem now identifies the solution set $R_1=\cdots=R_5=0$ locally with the Newton curve, parametrised by $w_6$. The holomorphic continuation of $\alpha\mapsto G_\alpha$ parametrises this local complex curve because $w_6=\upsilon(\alpha)$ and $\upsilon'(\alpha)\ne0$. Real $\alpha$ gives the family studied here. 

\section{Orientation by lifting holomorphic motions}\label{sec:lifting}
\subsection{Critical relations and the marked orbit}
\begin{definition}[Critical relations and first critical encounters]\label{def:encounter}
A critical relation for $g$ is an equality $g^m(p_i)=g^n(p_j)$ between labelled critical orbits, with $m,n\geq0$ and $(i,m)\ne(j,n)$. Here the free critical orbit can first meet the critical set by returning to $0$ or reaching the fixed root $-1$; the latter is called a \emph{capture}.

A \emph{first critical encounter} at time $k\geq1$ is a relation
\begin{equation}\label{eq:encounter}
 G_\alpha^k(0)=d,\qquad d\in\{0,-1\},\qquad
 G_\alpha^j(0)\notin\{0,-1\}\quad(1\leq j<k).
\end{equation}
\end{definition}
Such an orbit does not pass through $\infty$, since infinity is fixed. Fix a parameter with this property and write $g=G_\alpha$. Let $\mathcal P$ consist of the five roots and the orbit of $0$. This finite forward-invariant set contains every critical point. Thus $g$ is \emph{postcritically finite}: every critical point has a finite forward orbit.

To the five relations $R_i$, add
\[
 R_6(w)=g_w^{k-1}(w_6)-p_j(w),\qquad
 j=\begin{cases}6,&d=0,\\1,&d=-1.\end{cases}
\]
Let $\mathcal R=(R_1,\ldots,R_6)$ and
\[
 \kappa=(G_\alpha^{k-1})'(\upsilon).
\]
In what follows, $D\mathcal R$ is the Jacobian of the six relations in the critical-value coordinates at the encounter. No intermediate orbit point is critical, so $\kappa\ne0$. Dividing by $\kappa$ accounts for the orientation along the regular part of the critical orbit.

\subsection{Motions, lifts, and bounded distortion}
A \emph{holomorphic motion} of a finite set $X\subset\widehat\C$ over a disc $|\lambda|<\varepsilon$ is a family of injections $h_\lambda:X\to\widehat\C$ such that $h_0(x)=x$ and $\lambda\mapsto h_\lambda(x)$ is holomorphic for every $x$. Its infinitesimal motion is the vector $\dot h(x)=\partial_\lambda h_\lambda(x)|_{\lambda=0}$.

Here the postcritical set $X=g(\mathcal P)$ consists of all images $g^n(p_i)$ with $n\geq1$.
\begin{definition}[Lift and transfer operator]\label{def:lift}
For a motion $h_\lambda$ of $X$, put $w_i(\lambda)=h_\lambda(w_i)$. Its lift is defined near $\lambda=0$ by
\[
 \widehat h_\lambda(p_i)=p_i(w(\lambda))
 \quad\hbox{if }p_i\in g(\mathcal P),\qquad
 g_{w(\lambda)}(\widehat h_\lambda(x))=h_\lambda(g(x))
 \quad(x\in g(\mathcal P)\setminus\{p_i\}),
\]
with $\widehat h_0(x)=x$.
Differentiation defines the linear \emph{transfer operator} $\mathcal A:\C^X\to\C^X$ on the velocities of the marked points by $\mathcal A\dot h=\partial_\lambda\widehat h_\lambda|_0$.
\end{definition}
The implicit function theorem determines the lift at each regular point. Put
\[
 L_l(x)=\left.\frac{\partial g_w(x)}{\partial w_l}\right|_{w=w^0},
 \qquad p_{i,l}=\left.\frac{\partial p_i(w)}{\partial w_l}\right|_{w=w^0},
\]
where $w^0$ is the critical-value vector of $g$. The chain rule gives
\[
 (\mathcal A\dot h)(x)=
 \frac{\dot h(g(x))-\sum_{l=1}^6 L_l(x)\dot h(w_l)}{g'(x)}
\]
at regular marked points, and
\[
 (\mathcal A\dot h)(p_i)=\sum_{l=1}^6p_{i,l}\dot h(w_l)
\]
at critical marked points. 

We adapt the holomorphic-motion extension and normalised quasiconformal pullback construction of \cite[Appendix~C]{LSS2020} to the present slice. For an orientation-preserving quasiconformal homeomorphism $H$ of the sphere, the Beltrami coefficient is $\mu=\partial_{\bar z}H/\partial_zH$ almost everywhere, with $\|\mu\|_\infty<1$. For a prescribed coefficient, the images of three distinct points determine $H$ uniquely. For holomorphic $g$,
\[
 (g^*\mu)(z)=\mu(g(z))\frac{\overline{g'(z)}}{g'(z)}
\]
almost everywhere, so pullback preserves the dilatation bound. Write $\rho(\mathcal A)$ for the spectral radius of $\mathcal A$, the largest modulus of its eigenvalues. We verify the lifting construction for our normalisation before applying the transversality identities.

\begin{lemma}\label{lem:positive}
At every first critical encounter,
\begin{equation}\label{eq:positive}
 \frac{\det D\mathcal R}{\kappa}>0.
\end{equation}
\end{lemma}
\begin{proof}
\emph{Bounding the spectrum.} After one lift, the motion fixes $-1$ and, if $0\in g(\mathcal P)$, also $0$, because the corresponding critical points are constant on the slice. If $0\notin g(\mathcal P)$, we extend the motion by $h_\lambda(0)=0$. We also add $\infty$ as a fixed point. On a smaller parameter disc this normalised motion extends to the sphere.

We start the normalised pullback construction with this extension of the first lift.
Let $\mu_\lambda$ be the complex dilatation of this extension. Integrate the successive pullbacks $(g^m)^*\mu_\lambda$, always with the same normalisation, and denote the resulting quasiconformal maps by $h_\lambda^{(m)}$. Then
\[
 h_\lambda^{(m)}\circ g\circ(h_\lambda^{(m+1)})^{-1}
\]
is rational, preserves the critical multiplicities, has marked critical points $-1,0$, and fixes $\infty$. Its critical values are $h_\lambda^{(m)}(w_i)$. Since the Beltrami coefficients have $L^\infty$-norm $O(|\lambda|)$ with an implied constant independent of $m$, the normalised maps converge uniformly to the identity as $\lambda\to0$. Shrinking the disc therefore keeps all the resulting rational maps in the same local chart. By Lemma~\ref{lem:coordinates}, they coincide with the corresponding members of the deformation $g_w$. The restriction of $h_\lambda^{(m+1)}$ to $g(\mathcal P)$ is the required lift. The pulled-back Beltrami coefficients depend holomorphically on $\lambda$, and their normalised solutions therefore depend holomorphically on $\lambda$ as well.

For each \(x\in g(\mathcal P)\), consider the motion that takes \(x\) to
\(x+\lambda\) and leaves the other marked points in place. Its tangent
vector at \(\lambda=0\) is the coordinate vector \(e_x\). By the uniform
dilatation bound and the normalisation at \(-1,0,\infty\), we can choose
\(r>0\) so that all successive lifts of these motions are bounded in the
affine chart on \(|\lambda|\le r\). The derivative at zero of the \(n\)th
lift is \(\mathcal A^n e_x\). Cauchy's estimate on \(|\lambda|=r\) then implies
\[
  \sup_{n\geq 0}\|\mathcal A^n e_x\|<\infty
  \qquad (x\in g(\mathcal P)).
\]
The vectors \(e_x\) form a basis, so \(\rho(\mathcal A)\leq 1\).

\emph{Excluding the eigenvalue one.}
Each of the five roots is a fixed critical point. The remaining critical
point, \(0\), visits distinct points until time \(k\), when it either
returns to \(0\) or lands on the root \(-1\). Indeed, a repetition among
\(g(0),\ldots,g^{k-1}(0)\) would put the orbit on a cycle containing
neither target, contrary to \eqref{eq:encounter}.
It follows that the five fixed-root relations and the relation at
time \(k\) generate all equalities between labelled orbit points by
forward iteration and transitivity. They form a full collection in the
sense of \cite[Definition~3.6]{LSS2019}.

The five fixed critical points rule out the flexible Latt\`es case,
since a flexible Latt\`es map has no periodic critical point
\cite[Remark~3.3]{LSS2019}. The transversality theorem
\cite[Theorem~3.2 and Remark~3.2]{LSS2019} now gives rank six for the
differential of these relations on the nine-dimensional multiplicity
stratum. Its kernel has dimension three. It contains the tangent space
to the M\"obius conjugacy orbit, since conjugation preserves each
relation. This orbit also has dimension three, so its tangent space is
the whole kernel.

To check transversality of the slice, take an infinitesimal conjugacy tangent to it. The associated vector field vanishes at $-1$ and $0$. It also vanishes at $\infty$, since that fixed point has multiplier $5/4\ne1$. Consequently, the vector field is  identically zero, making $D\mathcal R$ invertible on the slice. By Theorem~4.1 of \cite{LSS2020}, $1$ is not an eigenvalue of $\mathcal A$.

\emph{Determining the sign.} Put $x_m=G_\alpha^m(0)$. With the derivatives $L_l$ and $p_{i,l}$ defined above, introduce the polynomial matrix $\mathcal D(\eta)$, where $\eta$ is an auxiliary scalar, by
\[
 \mathcal D_{il}(\eta)=\delta_{il}-\eta p_{i,l}\quad(1\leq i\leq5),
\]
\[
 \mathcal D_{6l}(\eta)=\delta_{6l}
 +\sum_{m=1}^{k-1}\frac{\eta^mL_l(x_m)}{(G_\alpha^m)'(\upsilon)}.
\]
Because the target $p_j$ is fixed on the slice, the chain rule yields
\[
 \det\mathcal D(0)=1,\qquad
 \det\mathcal D(1)=\frac{\det D\mathcal R}{\kappa}.
\]
By \cite[Proposition~4.2]{LSS2020}, which also applies to nonreal marked points,
\[
 \det\mathcal D(\eta)=0
 \quad\Longleftrightarrow\quad
 \det(\Id-\eta\mathcal A)=0.
\]
There are no exceptional values of the auxiliary scalar here: all six relations end at critical points.

For real $\eta$, conjugation exchanges the same two pairs of rows and columns of $\mathcal D(\eta)$ and fixes the real indices. The row and column permutations have the same sign, so the determinant is real. A zero with $0<\eta<1$ would produce an eigenvalue $1/\eta>1$ of $\mathcal A$, contradicting the spectral bound. Transversality excludes a zero at $\eta=1$. The determinant has no zero on $[0,1]$ and equals one at zero, so it is positive at one.
\end{proof}

\section{Orientation along the Newton curve}\label{sec:orientation}
At a first critical encounter with target $d$, divide the parameter derivative of the relation by the derivative along the orbit starting at the critical value $\upsilon=\upsilon(\alpha)$. Denote this ratio by
\[
 \mathcal Q_d(\alpha)=
 \frac{\displaystyle\frac{d}{d\alpha}\bigl(G_\alpha^k(0)-d\bigr)}
 {(G_\alpha^{k-1})'(\upsilon)}.
\]

\begin{proposition}\label{prop:orientation}
At every first critical encounter, $\mathcal Q_d(\alpha)<0$.
\end{proposition}
\begin{proof}
Along the Newton curve, Lemma~\ref{lem:B} allows us to solve the five fixed-root relations for $w_1,\ldots,w_5$ in terms of $w_6=\upsilon$. By the Schur complement formula,
\begin{equation}\label{eq:schur}
 \frac{\det D\mathcal R}{\kappa}
 =\det B(\alpha)\,
   \frac1\kappa\frac{d}{d\upsilon}
       \bigl(G_\alpha^k(0)-d\bigr).
\end{equation}
It remains to determine the constant sign of $\det B$.

At $c=c_{\mathrm{per}}$, the orbit of $0$ has period two. Put $\alpha_{\mathrm{per}}=\alpha(c_{\mathrm{per}})$. From \eqref{eq:family},
\[
 F_c^2(0)=\frac{4-c^5}{c(5-c^5)},\quad
 \left.\frac{d}{dc}F_c^2(0)\right|_{c_{\mathrm{per}}}=-5c_{\mathrm{per}}^3,
 \quad F_{c_{\mathrm{per}}}'(1/c_{\mathrm{per}})=20.
\]
Thus the oriented ratio is $-1/c_{\mathrm{per}}^2<0$. Conjugation by $s(c)>0$ and the increasing change $c\mapsto\alpha$ preserve this sign at the return to zero. Since $d\upsilon/d\alpha<0$, the final ratio in \eqref{eq:schur} is positive at this parameter. Lemma~\ref{lem:positive} gives $\det B(\alpha_{\mathrm{per}})>0$.

Lemma~\ref{lem:B} now implies $\det B>0$ throughout the interval. Applying \eqref{eq:schur} again and using \eqref{eq:vnormal} yields $\mathcal Q_d<0$ for both targets $d=0,-1$.
\end{proof}

In the original coordinate, the proposition reads
\begin{equation}\label{eq:orient-original}
 \frac{\displaystyle\frac{d}{dc}\bigl(F_c^k(0)-d(c)\bigr)}
 {(F_c^{k-1})'(1/c)}<0,
 \qquad d(c)=0\ \hbox{or}\ r(c),
\end{equation}
at the corresponding first encounter. In a capture, the derivative in the numerator includes the derivative of the moving root $r(c)$.

\section{Creation of branches and monotonicity}\label{sec:branches}
\subsection{Turning points of the iterates}
For $G_\alpha$ acting on the circle, write $G_\alpha^{-j}(S)=\{x\in\widehat\R:G_\alpha^j(x)\in S\}$ and, for $n\geq1$, define
\[
 \mathcal C_n(\alpha)=\bigcup_{j=0}^{n-1}G_\alpha^{-j}\{-1,0\},
 \qquad q_n(\alpha)=\#\mathcal C_n(\alpha).
\]
The cardinality $q_n$ counts each point once, including when its orbit visits the critical set more than once. Since the critical local degrees are even, $\mathcal C_n$ is exactly the set of turning points of $G_\alpha^n$: an iterate is regular until an orbit meets a critical point, and the resulting product of local degrees is even. In particular, $q_n\geq2$.

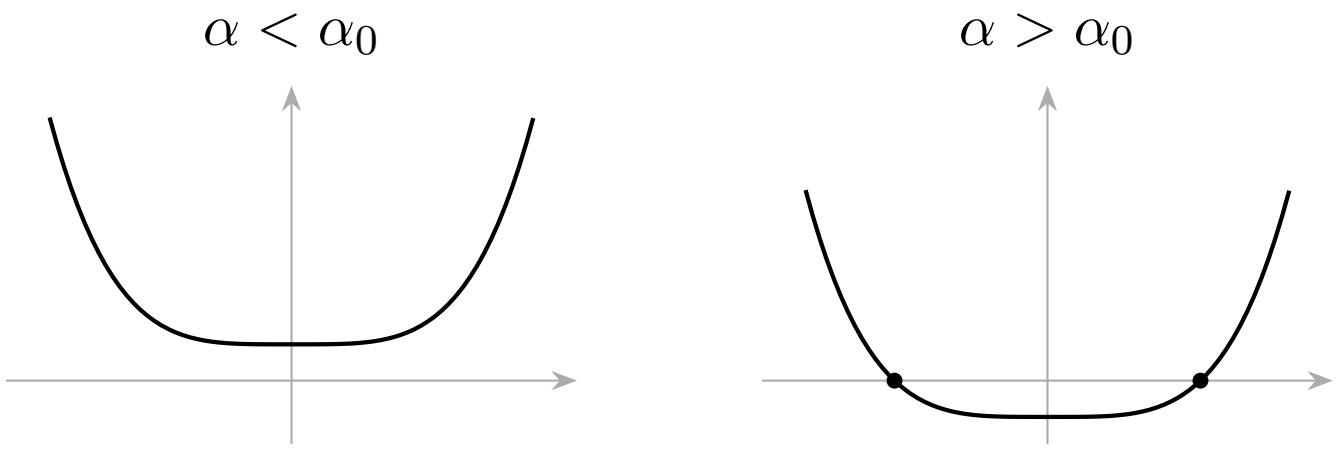
\begin{figure}[htbp]
\centering
\begin{tikzpicture}[x=1.6cm,y=1.5cm,>=Stealth]
\begin{scope}
\draw[->,gray!65] (-1.18,0)--(1.18,0);
\draw[->,gray!65] (0,-.28)--(0,1.3);
\draw[black,thick,domain=-1:1,samples=70] plot (\x,{(\x)^4+.16});
\node at (0,1.53) {$\alpha<\alpha_0$};
\end{scope}
\begin{scope}[xshift=5cm]
\draw[->,gray!65] (-1.18,0)--(1.18,0);
\draw[->,gray!65] (0,-.28)--(0,1.3);
\draw[black,thick,domain=-1:1,samples=70] plot (\x,{(\x)^4-.16});
\fill[black] (-.6324555,0) circle (1.5pt) (.6324555,0) circle (1.5pt);
\node at (0,1.53) {$\alpha>\alpha_0$};
\end{scope}
\end{tikzpicture}
\caption{A critical encounter in the oriented coordinate. As the parameter increases, the minimum passes below the target level and two preimages appear.}
\label{fig:birth}
\end{figure}

\begin{lemma}\label{lem:birth}
For every integer $n\geq1$, the function $q_n$ is nondecreasing.
\end{lemma}
\begin{proof}
The number of points in $\mathcal C_n$ is locally constant as long as no new critical relation of length less than $n$ occurs. Indeed, regular preimages continue by the implicit function theorem, and a collision of preimages requires the orbit of a critical point to meet another critical point. The relation $G_\alpha(-1)=-1$ persists and does not unfold. The only relations that can change the count are the first encounters \eqref{eq:encounter} with $k<n$.

Fix such a parameter $\alpha_0$. Write $T_\alpha=G_\alpha^k$ near $0$. The first step has a minimum of degree four, and the remaining steps are regular. There are $\gamma\ne0$ and an analytic function $\Delta$ such that
\begin{equation}\label{eq:birth}
 T_\alpha(x)-d=\Delta(\alpha)+\gamma x^4
 +O\bigl(|x|^5+|\alpha-\alpha_0||x|^4\bigr),
 \quad \Delta(\alpha_0)=0.
\end{equation}
The quartic coefficient of $G_\alpha$ at zero is $5(1-\alpha)/\alpha^2>0$, so $\sgn\gamma=\sgn (G_{\alpha_0}^{k-1})'(\upsilon)$. By Proposition~\ref{prop:orientation}, $\Delta'(\alpha_0)/\gamma<0$. In the leading equation $x^4=-\Delta(\alpha)/\gamma$, the right-hand side is positive precisely on the side of larger parameters.

For $\alpha<\alpha_0$ sufficiently close, $T_\alpha(x)=d$ has no real solution near zero. For $\alpha>\alpha_0$, there are two, one on each side. The derivative has the sign of $\gamma x^3$, so there are no further solutions in a sufficiently small neighbourhood. At $\alpha=\alpha_0$ the two solutions merge at zero, which already belongs to $\mathcal C_n$; see Figure~\ref{fig:birth}.

Now consider repeated visits to the target. For a capture, $d=-1$, all subsequent iterates stay at $-1$. Near the fixed quadratic maximum $-1$, the equation $G_\alpha(x)=-1$ has no other solution. Repeated visits to the root add no local branches: the only new preimages of $-1$ near zero are the two found above.

For a return to $d=0$, use $T_\alpha$ and, if needed, reverse both coordinates to make its quartic term positive. For $\alpha<\alpha_0$ the critical value is positive, so $T_\alpha$ has no zero close to the origin. This also excludes points of $T_\alpha^{-j}\{0\}$ tending to zero, for any fixed $j\geq1$, as $\alpha$ approaches $\alpha_0$ from below: a penultimate iterate would then solve $T_\alpha(y)=0$ with $y\to0$. On the side $\alpha>\alpha_0$, all additional preimages increase the count. The critical point zero itself is always present.

Every point of $\mathcal C_n(\alpha_0)$ has a continuation in $\mathcal C_n(\alpha)$: follow regular inverse branches up to its first arrival at one of the two critical points. Their positions, $-1$ and $0$, are independent of $\alpha$. Consequently, in disjoint neighbourhoods of the points of the base set, there is at least one persistent point on each side of the parameter.

By compactness of $\widehat\R$, any sequence $x_j\in\mathcal C_n(\alpha_j)$ with $\alpha_j\to\alpha_0$ has a convergent subsequence. Passing to a further subsequence fixes an integer $0\leq m<n$ and a target $d\in\{-1,0\}$ such that $G_{\alpha_j}^m(x_j)=d$. Continuity then places the limit in $\mathcal C_n(\alpha_0)$.

To see that the preceding cases exhaust all possible
collisions, fix $x_0\in\mathcal C_n(\alpha_0)$ and let
$j<n$ be the first time its orbit reaches $\{-1,0\}$.
The preceding iterates are regular, so local inverse
branches reduce every nearby preimage equation to one
near the first critical point reached.

If this point is $-1$, all subsequent critical visits
remain at the fixed root and create no additional
branches. If it is $0$, subsequent critical visits
occur, in the capture case, at time $j+k$ and
thereafter at $-1$, or, in the return case, precisely
at times $j+mk$, $m\geq1$.

Thus every possible collision reduces to one of the
local configurations analysed above. In particular,
no additional preimages appear for
$\alpha<\alpha_0$. Together with the persistent
continuations and compactness, this gives
\[
q_n(\alpha_0^-)=q_n(\alpha_0)
\leq q_n(\alpha_0^+).
\]

For each $n\geq1$, only finitely many parameter values have a first critical encounter at a time $k<n$. Indeed, in the original coordinate the iterates of zero are rational functions of $c$. Clearing denominators in the return equation, or in $p_c(F_c^k(0))=0$ for a capture, leads to polynomial equations. None is identically zero, because for each fixed $k$ we have
$F_c^k(0)\sim(4/5)^{k-1}/c$ as $c\to0^+$. Between consecutive encounters the count is constant. At each encounter, the local argument above shows that it can only increase.
\end{proof}

\subsection{Comparing the two growth rates}
The cylinder partition also cuts at the poles and at infinity. We now compare its growth rate with that of the turning-point partition.

\begin{lemma}\label{lem:entropy-count}
For every parameter,
\[
 h(c)=\lim_{n\to\infty}\frac1n\log q_n(\alpha(c)).
\]
\end{lemma}
\begin{proof}
A sufficiently large positive real value has three real preimages, in the branches corresponding under $x=sz$ to $J_2,J_3,J_4$, with signs $-,+,+$. Their signs sum to one, so $G_\alpha$ has topological degree one on the circle. Identify the circle with $\R/\Z$. For the quotient map $\pi$, a lift $\widetilde G:\R\to\R$ satisfies $\pi\circ\widetilde G=G_\alpha\circ\pi$. Degree one gives
$\widetilde G(x+1)=\widetilde G(x)+1$. There is $M_0<\infty$ such that
$|\widetilde G(x)-x|\leq M_0$, whence
\[
 |\widetilde G^n(x)-x|\leq nM_0.
\]
Over each component of $\widehat\R\setminus\mathcal C_n$, the map $\widetilde G^n$ is strictly monotone on each lifted interval. Its image can wind around the circle upon projection. The length of its image interval is at most $1+2nM_0$. Such a branch therefore contains at most $2nM_0+2$ preimages of a prescribed point of the circle, possibly together with its endpoints.

In the original partition, the cuts in addition to the two critical points are the two poles and the separation at $\infty$. Since $\infty$ is fixed and its first preimages are the two poles and itself, the full set of cuts for cylinders of length $n$ is
\[
 \mathcal C_n\cup G_\alpha^{-n}\{\infty\}.
\]
Counting components of its complement in the circle gives
\[
 q_n\leq\ell_n(F_c)\leq(2nM_0+4)q_n.
\]
The difference of the logarithms, divided by $n$, tends to zero. The same image-length bound shows that a minimal partition into arcs on which $G_\alpha^n$ is injective and monotone has between $q_n$ and $(2nM_0+4)q_n$ elements. The piecewise monotone circle entropy formula \cite{MisiurewiczSzlenk1980} identifies their logarithmic growth rate with $h(c)$. This also proves the cylinder formula \eqref{eq:entropy}.
\end{proof}

\begin{proof}[Proof of Theorem~\ref{thm:main}]
If $\beta_1<\beta_2$, then $\alpha(\beta_1)<\alpha(\beta_2)$. By Lemma~\ref{lem:birth},
$q_n(\alpha(\beta_1))\leq q_n(\alpha(\beta_2))$ for every $n$. Applying Lemma~\ref{lem:entropy-count} and taking limits yields $h(\beta_1)\leq h(\beta_2)$.
\end{proof}

\section*{Declarations}
\noindent\textbf{Funding.} Henrique M. Oliveira was partially supported by Funda\c{c}\~ao para a Ci\^encia e a Tecnologia (FCT), Portugal, through CAMGSD, under projects UID/04459/2025 and UID/PRR/04459/2025.

\smallskip
\noindent\textbf{Competing interests.} The authors declare no competing interests.

\smallskip
\noindent\textbf{Data and code availability.} No empirical data were used in this theoretical study. The Wolfram Mathematica notebook used to compute and plot the entropy curve in Figure~\ref{fig:entropy} is available at \href{https://doi.org/10.5281/zenodo.24555908}{doi:10.5281/zenodo.24555908}.

\smallskip
\noindent\textbf{Author contributions.} Both authors contributed equally to this work.

\smallskip
\noindent\textbf{Use of generative AI.} ChatGPT (OpenAI) assisted with manuscript revision. The authors are responsible for the content.

\AddToHookNext{cmd/bibitem/before}{\setlength{\itemsep}{1.5pt plus .5pt}}
\bibliographystyle{plain}
\bibliography{Newton_Entropy_Monotonicity}
\end{document}